\documentclass[11pt]{article}
\usepackage{amsmath,amssymb,indentfirst,tikz}
\usepackage[hidelinks,bookmarksnumbered,bookmarksopen,pdfpagemode=UseOutlines]{hyperref}

\newtheorem{theo}{Theorem}[section]
\newtheorem{conj}[theo]{Conjecture}
\newtheorem{lem}[theo]{Lemma}
\newtheorem{obs}[theo]{Observation}
\newtheorem{coro}[theo]{Corollary}

\newcommand{\pf}{\noindent\textit{Proof.} }
\newcommand{\qed}{\hfill\rule{4pt}{7pt}}

\begin{document}

\title{Proof of a conjecture on
$2$-connected subgraphs of all orders}
\author{Limin Gao\footnote{E-mail:
gaolimin@nuaa.edu.cn.}\\
Qing Cui\footnote{E-mail:
cui@nuaa.edu.cn.}\\
\smallskip\\
School of Mathematics\\
Nanjing University of Aeronautics and Astronautics\\
Nanjing 210016, P.R. China}
\date{}

\pdfbookmark[1]{Abstract}{abstract}

\maketitle

\begin{abstract}
Yin and Wu [Discrete Appl. Math. 387 (2026) 129--136] proved that
every $2$-connected graph $G$ of order $n$ with $\delta(G)\geq n/3+1$
contains a $2$-connected subgraph of order $\ell$ for each integer $\ell$
with $4\leq \ell\leq n$.
Liu and Ning [Discrete Appl. Math. 399 (2027) 337--345] later
showed that the same conclusion holds if $\delta(G)\geq n/4+2$.
Kashima constructed, for infinitely many values of $n$, a $2$-connected
graph $G$ of order $n$ with $\delta(G)=\sqrt{3n+1}-2$ for which
this conclusion fails and conjectured that $\delta(G)\geq\sqrt{3n}$ suffices.
In this paper, we prove Kashima's conjecture in a stronger form.
We show that $\delta(G)>\sqrt{3n+1}-2$ suffices and that this bound
is best possible for infinitely many values of $n$.
More precisely, we prove that for each integer $d\geq2$, the least
order of a $2$-connected graph with minimum degree $d$ for which
the conclusion fails is $(d+1)(m+1)-(3m-d)$, where $m=\lceil d/3\rceil$.
\end{abstract}

\hspace{10pt}\textbf{Keywords:} $2$-connected graph, minimum degree, interpolation property

\hspace{10pt}\textbf{Mathematics Subject Classification:} 05C40, 05C35

\newpage

\section{Introduction}

For terminology and notation not defined here, we follow Bondy and Murty~\cite{BM08}.
All graphs are finite, undirected and simple. For a graph $G$ with vertex set
$V(G)$ and edge set $E(G)$, its order and size are $|G|=|V(G)|$ and $e(G)=|E(G)|$,
respectively. For $v\in V(G)$, let $N_G(v)$ be the set of its neighbors,
$N_G[v]=N_G(v)\cup\{v\}$ its closed neighborhood and $d_G(v)=|N_G(v)|$ its degree.
We write $\delta(G)$ for the minimum degree of $G$. When the graph is clear,
we omit the subscript $G$.

For $X\subseteq V(G)$, let $G[X]$ denote the subgraph induced by $X$,
$e_X=e(G[X])$ and $d_X(v)=d_{G[X]}(v)$ for $v\in X$.
Write $G-X=G[V(G)\setminus X]$ and $G-v=G-\{v\}$.
We use vertex connectivity throughout. A $k$-connected graph has at least
$k+1$ vertices and remains connected after the deletion of fewer than $k$ vertices.
For distinct vertices $x,y$, write $G+xy$ for the graph obtained by adding
$xy$ if absent, and $G-xy$ for the graph obtained by deleting the edge $xy$
when present. A vertex or edge whose deletion increases the number of
components is a \emph{cut vertex} or a \emph{bridge}, respectively.
We write $K_n$ for the complete graph of order $n$ and $K_{s,t}$ for the
complete bipartite graph with part sizes $s$ and $t$.
The length of a path or cycle is its number of edges. A cycle of length $\ell$ is
an $\ell$-cycle, and a $3$-cycle is a triangle. An $(x,y)$-path
has ends $x,y$, and its other vertices are its internal vertices.
The distance $\operatorname{dist}_G(x,y)$ is the length of a shortest
$(x,y)$-path, or $\infty$ if none exists.

An integer-valued graph invariant has the \emph{interpolation property}
on a family of graphs if it takes every integer between any two of its
values there. Schuster~\cite{Sc83} proved that the number of leaves has
the interpolation property on the family of spanning trees of a connected
graph. For related results, see Harary and Plantholt~\cite{HP89}.

Let $S_2(G)$ be the set of orders of $2$-connected subgraphs of $G$.
An order $\ell$ is \emph{missing} if $\ell\notin S_2(G)$.
We take $\{a,\ldots,b\}$ to be empty when $a>b$. For a $2$-connected graph $G$ of order $n\geq4$,
we seek minimum degree conditions ensuring that $\{4,\ldots,n\}\subseteq S_2(G)$.
Since $n\in S_2(G)$, this is equivalent to requiring that $4\in S_2(G)$
and that the order function have the interpolation property on the
$2$-connected subgraphs of $G$ of order at least four.

A graph of order $n\geq3$ is \emph{Hamiltonian} if it contains an $n$-cycle
and \emph{pancyclic} if it contains an $\ell$-cycle for each $3\leq\ell\leq n$.
Bondy~\cite{Bo71} proved that a Hamiltonian graph of order $n$ and size at least $n^2/4$
is either pancyclic or, when $n$ is even, isomorphic to $K_{n/2,n/2}$.
Together with Dirac's theorem~\cite{Di52}, this implies that every graph $G$
of order $n$ with $\delta(G)>n/2$ is pancyclic.
Since every cycle is $2$-connected, such a graph also contains a $2$-connected
subgraph of each order from $3$ to $n$.
The bound is best possible if a triangle is required, as shown by
$K_{\lfloor n/2\rfloor,\lceil n/2\rceil}$, the extremal graph in Mantel's theorem~\cite{Ma07}.

Motivated by Bondy's theorem, Yin and Wu~\cite{YW26} considered the following problem.
For integers $k\geq1$ and $n\geq s\geq k+1$, let $f(n,k,s)$ be the least positive integer $d$
such that every $k$-connected graph of order $n$ with minimum degree at least $d$
contains a $k$-connected subgraph of order $\ell$ for each $s\leq\ell\leq n$.
They asked for the value of $f(n,k,s)$.
For $k\geq2$ and $n\geq2k$, they showed that
$f(n,k,k+1)=n-\lceil n/k\rceil+1$. The lower bound follows from
the Tur\'an graph~\cite{Tu41}, the complete $k$-partite graph of order $n$
whose part sizes differ by at most one.
In particular, $f(n,2,3)=\lfloor n/2\rfloor+1$ for $n\geq4$.
The situation changes considerably when the smallest required order is $4$.

Yin and Wu~\cite{YW26} proved that every $2$-connected graph $G$ of order $n$
with $\delta(G)\geq n/3+1$ satisfies $\{4,\ldots,n\}\subseteq S_2(G)$.
Equivalently, $f(n,2,4)\leq\lceil n/3\rceil+1$.
They further conjectured that each of the conditions $e(G)\geq n^{3/2}/2$
and $\delta(G)\geq\sqrt n$ would suffice.
Later, Liu and Ning~\cite{LN27} disproved both conjectures and proved that
$f(n,2,4)\leq\lceil n/4\rceil+2$.
Yang~\cite{Ya26} confirmed the conjecture in~\cite{LN27} that, for each fixed
integer $q\geq3$, the condition $\delta(G)\geq n/q$ suffices for all sufficiently large $n$.
Ozeki and Ueoro~\cite{OU26} obtained the first sublinear bound on the minimum degree,
namely $2n^{2/3}+6n^{1/3}+2$.
Very recently, Tian and Ye~\cite{TY26} improved this bound to $(1+\sqrt7)\sqrt n$.
They also gave an $O(n^3)$-time algorithm for finding a $2$-connected subgraph
of a prescribed order under their degree condition.

\begin{figure}[ht]
\centering
\begin{tikzpicture}[thickedge/.style={line width=.55pt},every node/.style={font=\small}]
\foreach \i/\s in {1/0,2/3.85,t/9.15}{
  \begin{scope}[shift={(\s,0)}]
  \draw (0,0) ellipse (1.37 and .86);
  \draw[thickedge] (-1.37,0)--(0,.38)--(1.37,0);
  \fill (-1.37,0) circle(2pt) (0,.38) circle(2pt) (1.37,0) circle(2pt);
  \node at (-1.01,-.19) {$x_{\i}$};
  \node at (1.01,-.19) {$y_{\i}$};
  \node at (0,.62) {$z_{\i}$};
  \node at (0,-.42) {$F_{\i}$};
  \end{scope}
}
\draw[thickedge] (1.37,0)--(2.48,0) (5.22,0)--(6.10,0) (6.90,0)--(7.78,0);
\node at (6.50,0) {$\cdots$};
\draw[thickedge,rounded corners=9pt] (-1.37,0)--(-1.86,0)--(-1.86,-1.34)--(11.01,-1.34)--(11.01,0)--(10.52,0);
\end{tikzpicture}
\caption{The graph $G_t$ (only the path $x_i z_i y_i$ is shown in each $F_i$).}
\label{fig1}
\end{figure}
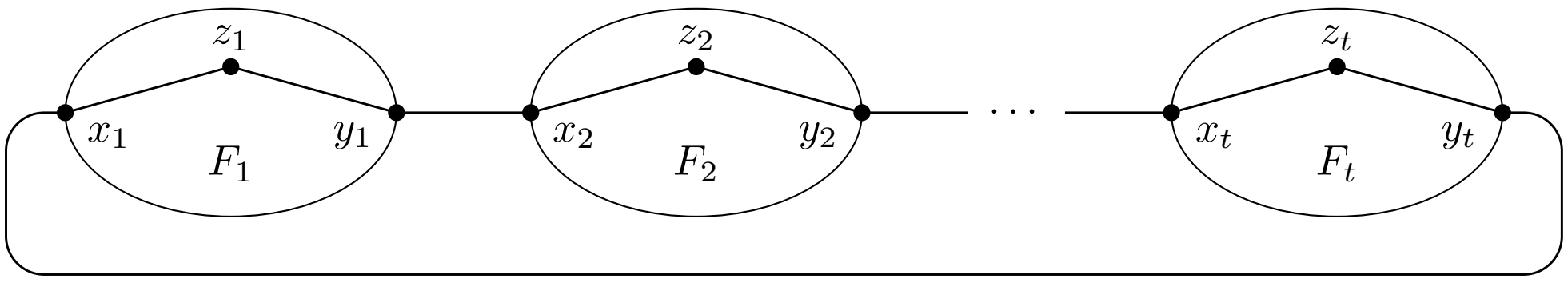

Kashima's construction, given in~\cite{OU26}, shows that for infinitely many
values of $n$ the conclusion fails even when $\delta(G)=\sqrt{3n+1}-2$.
For an integer $t\geq2$, take $t$ vertex-disjoint copies $F_1,\ldots,F_t$
of $K_{3t-2}$ with one edge $x_i y_i$ removed from each $F_i$.
Choose $z_i\in V(F_i)\setminus\{x_i,y_i\}$ for $1\leq i\leq t$.
Add the \emph{joining edges} $y_ix_{i+1}$ to obtain $G_t$, with indices
read modulo $t$ (see Figure~\ref{fig1}).

\vspace{15pt}
\vspace{10pt}

Clearly, $G_t$ is $2$-connected, since deleting any vertex leaves each $F_i$
connected and removes at most one of the edges joining the copies. Moreover,
\begin{align}\label{eqn1}
|G_t|=t(3t-2)\quad\text{and}\quad \delta(G_t)=3t-3=\sqrt{3|G_t|+1}-2.
\end{align}
However, $G_t$ has no $2$-connected subgraph of order $3t-1$.
Indeed, since $|F_i|=3t-2$, such a subgraph $H$ would meet more than one copy.
It would contain all the joining edges, since deleting any one of them
makes the others bridges. As $x_i y_i\notin E(G_t)$ and $\delta(H)\geq2$,
$H$ would contain at least three vertices of each $F_i$, giving $|H|\geq3t$.
In view of~\eqref{eqn1}, the above construction also disproves the minimum degree
conjecture of Yin and Wu~\cite{YW26} for infinitely many orders.

Kashima proposed the following conjecture, which was recorded by Ozeki and Ueoro~\cite{OU26}.

\begin{conj}\label{conj1.1}
\textnormal{(Kashima)}\enspace
Let $G$ be a $2$-connected graph of order $n$.
If $\delta(G)\geq\sqrt{3n}$, then $G$ contains a $2$-connected subgraph of order $\ell$
for each integer $\ell$ with $4\leq\ell\leq n$.
\end{conj}

By~\eqref{eqn1}, $\delta(G_t)/\sqrt{|G_t|}\to\sqrt3$ as $t\to\infty$,
so the coefficient $\sqrt3$ in Conjecture~\ref{conj1.1} cannot be decreased.
In this paper, we prove that the weaker condition $\delta(G)>\sqrt{3n+1}-2$
suffices. We obtain this bound by determining, for each fixed minimum degree,
the least order of a $2$-connected graph for which the conclusion fails.

For each integer $d\geq2$, let $m=\lceil d/3\rceil$ and $\rho=3m-d\in\{0,1,2\}$.
Put
\begin{align}\label{eqn2}
N_d=(d+1)(m+1)-(3m-d)=\frac{(d+2)^2-1+\rho(d-2)}{3}.
\end{align}

\begin{theo}\label{theo1.2}
For each integer $d\geq2$, the least order of a $2$-connected graph $G$
satisfying $\delta(G)=d$ and $\{4,\ldots,|G|\}\nsubseteq S_2(G)$ is $N_d$.
Moreover, this minimum is attained by a graph with no $2$-connected
subgraph of order $d+2$.
\end{theo}

Since $\sqrt{3n+1}-2<\sqrt{3n}$, the following theorem strengthens Conjecture~\ref{conj1.1}.

\begin{theo}\label{theo1.3}
Let $G$ be a $2$-connected graph of order $n$.
If $\delta(G)>\sqrt{3n+1}-2$, then $G$ contains a $2$-connected subgraph
of order $\ell$ for each integer $\ell$ with $4\leq\ell\leq n$.
The bound is best possible for infinitely many values of $n$.
\end{theo}

\pf Since $\delta(G)\geq2$, the degree condition and~\eqref{eqn2} give
\begin{align}
3n+1<(\delta(G)+2)^2\leq 3N_{\delta(G)}+1.\notag
\end{align}
Thus $n<N_{\delta(G)}$, so Theorem~\ref{theo1.2} gives
$\{4,\ldots,n\}\subseteq S_2(G)$.
For $n=t(3t-2)$ with $t\geq2$, Kashima's graph $G_t$ has minimum
degree $\sqrt{3n+1}-2$ by~\eqref{eqn1} but has no $2$-connected subgraph
of order $3t-1$. \qed

\bigskip

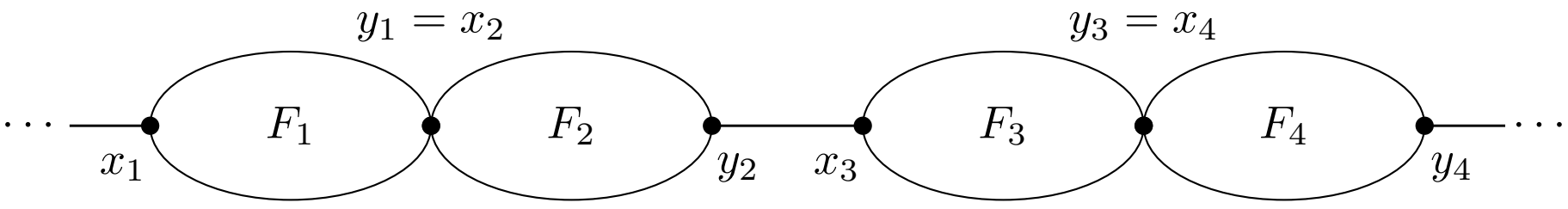
\begin{figure}[ht]
\centering
\begin{tikzpicture}[every node/.style={font=\small}]
\foreach \i/\a in {1/0,2/2.16,3/5.48,4/7.64}{
  \begin{scope}[shift={(\a,0)}]
  \draw (0,0) ellipse (1.08 and .57);
  \fill (-1.08,0) circle(2pt) (1.08,0) circle(2pt);
  \node at (0,0) {$F_{\i}$};
  \end{scope}
}
\draw[line width=.55pt] (-1.70,0)--(-1.08,0) (3.24,0)--(4.4,0) (8.72,0)--(9.34,0);
\node at (-1.99,0) {$\cdots$};
\node at (9.63,0) {$\cdots$};
\node at (1.08,.76) {$y_1=x_2$};
\node at (6.56,.76) {$y_3=x_4$};
\node at (-1.29,-.32) {$x_1$};
\node at (3.44,-.32) {$y_2$};
\node at (4.20,-.32) {$x_3$};
\node at (8.93,-.32) {$y_4$};
\end{tikzpicture}
\caption{Four consecutive copies in $J_d$ with $\rho=2$ and $m\geq3$. The edge $y_2x_3$ is retained.}
\label{fig2}
\end{figure}

We now modify Kashima's construction to attain the minimum in
Theorem~\ref{theo1.2} for every integer $d\geq2$. Take $m+1$ disjoint copies
$F_1,\ldots,F_{m+1}$ of $K_{d+1}$ and remove an edge $x_i y_i$ from each $F_i$.
As in Figure~\ref{fig1}, read the indices modulo $m+1$.
At any $\rho$ positions, possibly consecutive, identify $y_i$ with $x_{i+1}$
(merge them into a single vertex). At every other position add the edge $y_i x_{i+1}$.
Denote any graph obtained in this way by $J_d$.
Figure~\ref{fig2} illustrates the case $\rho=2$.

\vspace{15pt}
\vspace{10pt}

We verify a slightly more general construction that will also be used in Section 6.
Let $t\geq2$ and $n_1,\ldots,n_t\geq3$ be integers. Start with disjoint
graphs $F_i=K_{n_i}-x_i y_i$ for $1\leq i\leq t$, with indices modulo $t$.
Make $c$ identifications as above, where $0\leq c<t$, and add the joining
edges at all other positions. The resulting graph has order $\sum_{i=1}^t n_i-c$
and minimum degree $\min_i(n_i-1)$. Indeed, each $F_i$ has a vertex belonging
to no other copy, and every such vertex has degree $n_i-1$. An identified
vertex $y_i=x_{i+1}$ has degree $n_i+n_{i+1}-4\geq n_i-1$.
Choosing $z_i\in V(F_i)\setminus\{x_i,y_i\}$ as before, we obtain a cycle of
length $3t-c$ from the paths $x_i z_i y_i$ and the joining edges.
Every remaining vertex has at least two neighbors on this cycle, so adding these
vertices one at a time preserves $2$-connectivity.

Let $H$ be a $2$-connected subgraph contained in no single copy.
It must contain a joining edge, since deleting all joining edges leaves
chains of copies in which consecutive copies share only a cut vertex.
Let $e=y_i x_{i+1}$ be such an edge, and let $C$ be a cycle of $H$
containing $e$. Deleting $e$ from the entire graph leaves a chain of
copies from $F_{i+1}$ to $F_i$. Thus the $(x_{i+1},y_i)$-path $C-e$
contains an $(x_j,y_j)$-path in each $F_j$. Since $x_jy_j\notin E(F_j)$,
each such path has at least three vertices. Counting each of the $c$
shared vertices only once, we obtain $|H|\geq3t-c$.

For $J_d$ we have $t=m+1$, $n_i=d+1$ and $c=\rho<t$. Thus $|J_d|=N_d\geq 2d+1$
and $\delta(J_d)=d$. Every $2$-connected subgraph of $J_d$ has order at most
$d+1$ or at least $3t-\rho=d+3$, so $d+2\notin S_2(J_d)$.
In particular, $J_2$ is a $5$-cycle. When $d=3t-3$, we have $\rho=0$,
so $J_{3t-3}=G_t$, $N_{3t-3}=t(3t-2)$ and $d+2=3t-1$.

It remains to prove that every $2$-connected graph $G$ of order $n<N_d$
with $\delta(G)=d$ satisfies $\{4,\ldots,n\}\subseteq S_2(G)$.
In Section 2, we give some preliminary results. In Section 3, we prove two
lemmas on vertex deletion. In Section 4, we deal with small orders, and in
Section 5, we complete the proof of Theorem~\ref{theo1.2}.
In Section 6, we apply Theorems~\ref{theo1.2} and~\ref{theo1.3} to obtain
bounds on $f(n,2,4)$ (see Corollary~\ref{coro6.1}).

\section{Preliminaries}

In this section, we first give a sufficient condition for the existence of $2$-connected
subgraphs of small orders. We then derive bounds on the number of vertices
outside a $2$-connected subgraph using a shortest ear.

Reiman~\cite{Re58} showed that a graph of order $n$ and size greater than
$n(1+\sqrt{4n-3})/4$ contains a $4$-cycle.
By counting paths of length two with a fixed endvertex, Tian and Ye~\cite{TY26}
obtained $2$-connected subgraphs of all orders from $4$ to $(c-1/c)\sqrt n+1$
when $G$ is $2$-connected and $\delta(G)\geq c\sqrt n$, where $c\geq\sqrt3$.
To prove Theorem~\ref{theo1.2}, we shall need a weaker degree condition.
The following lemma also keeps track of the integer part of the bound.

\begin{lem}\label{lem2.1}
Let $G$ be a graph of order $n$ with minimum degree $d$.
If $d(d-1)>2(n-1)$, then $G$ contains a $2$-connected subgraph of order $\ell$
for every integer $\ell$ with
\begin{align}
4\leq\ell\leq d+1-\left\lfloor\frac{n-1}{d}\right\rfloor. \notag
\end{align}
\end{lem}

\pf Fix $u\in V(G)$. For $x\in V(G)\setminus\{u\}$ and $v\in N(u)$, put
\begin{align}
 c_u(x)=|N(x)\cap N(u)|,\qquad
 R_u(v)=\{x\in N(v)\setminus\{u\}:c_u(x)\geq2\}.\notag
\end{align}
We first establish an implication that holds without the degree hypothesis
and will also be used in Section 4. For any $v\in N(u)$, if some
$x_1\in R_u(v)$ has $c_u(x_1)\geq3$, then
\begin{align}\label{eqn3}
\{4,\ldots,|R_u(v)|+2\}\subseteq S_2(G).
\end{align}
Choose distinct $y_1,y_2\in (N(x_1)\cap N(u))\setminus\{v\}$.
Start with the $4$-cycle $uvx_1y_1u$ and keep $y_2$ in reserve.
As long as possible, choose a vertex $x\in R_u(v)\setminus\{y_2\}$ not yet in
the graph and a vertex $y\in(N(x)\cap N(u))\setminus\{v,y_2\}$, and add
the cycle $uvxyu$. The union is $2$-connected since the two graphs share
the edge $uv$. If both $x$ and $y$ are new, we realize the intermediate
order separately by adding $y_2$ with edges $uy_2,x_1y_2$ to the preceding
graph. We continue with the union that omits $y_2$.

Finally, add $y_2$ with the same two edges. Each remaining $x\in R_u(v)$
has both $v$ and $y_2$ as neighbors, since otherwise a cycle through $uv$
and $x$ avoiding $y_2$ was available. Add these vertices one at a time.
The final graph contains $R_u(v)\cup\{u,v\}$, proving~\eqref{eqn3}.

Now count paths $uvx$ with weight $1/c_u(x)$. Each $x\ne u$ with
$c_u(x)>0$ contributes exactly one in total, so
\begin{align}
\sum_{v\in N(u)}\sum_{x\in N(v)\setminus\{u\}}\frac{1}{c_u(x)}\leq n-1.\notag
\end{align}
As $d_G(u)\geq d$, some $v\in N(u)$ has inner sum at most
$(n-1)/d<(d-1)/2$. There are at least $d-1$ summands, so one is less
than $1/2$ and at most $\lfloor(n-1)/d\rfloor$ are equal to one.
Thus some $x_1\in R_u(v)$ has $c_u(x_1)\geq3$ and
$|R_u(v)|\geq d-1-\lfloor(n-1)/d\rfloor$. The result follows from~\eqref{eqn3}. \qed

\bigskip

Let $G$ be $2$-connected with order $n$ and minimum degree $d$, and let
$X\subsetneq V(G)$ with $G[X]$ $2$-connected. An \emph{$X$-ear} is a path
with distinct ends in $X$ and at least one internal vertex, all internal
vertices lying outside $X$. Such a path exists since each component of $G-X$
has at least two neighbors in $X$, as in Whitney's ear decomposition
theorem~\cite{Wh32} (see also~\cite{BM08}).

Replacing edges by paths with the same ends and distinct new internal
vertices gives a \emph{subdivision} and preserves $2$-connectivity.
Let $P=av_1\cdots v_rb$ be an $X$-ear. Replacing $ab$ in $G[X]+ab$ by $P$
gives a $2$-connected spanning subgraph of $G[X]\cup P$. Thus $G[X]\cup P$
is $2$-connected whether or not $ab\in E(G)$.
We use the following form of the extension argument in~\cite{LN27}.
To obtain a $2$-connected subgraph of order $|X|+1$, it suffices to find a set
$Z\subseteq X\setminus\{a,b\}$ such that
\begin{align}\label{eqn4}
|Z|=r-1\quad\text{and}\quad G[X\setminus Z]+ab\ \text{is $2$-connected}.
\end{align}
Indeed, replacing $ab$ in $G[X\setminus Z]+ab$ by $P$ gives a subdivision
of order $|X|-(r-1)+r=|X|+1$ that is a $2$-connected subgraph of $G$.

In Sections 4 and 5, for $G,X$ as above, put $s=|X|$ and $Q=G-X$.
Let $P=av_1\cdots v_rb$ be a shortest $X$-ear. For $i\in X$ put
$A_i=N_G(i)\setminus X$, and let
\begin{align}
 B=\{i\in X:A_i\ne\emptyset\},\quad p=|B|,\quad
 W=V(Q)\setminus\bigcup_{i\in X}A_i.\notag
\end{align}
In particular, $a,b\in B$ and $p\geq2$.
For distinct $i,j\in B$, any path in $Q$ from $A_i$ to $A_j$ has length
at least $r-1$, since adjoining the edges to $i$ and $j$ gives an $X$-ear.
Here a vertex in both sets counts as a path of length zero.
Suppose $r\geq2$. Then the sets $A_i$ are pairwise disjoint, so each
vertex of $Q$ has at most one neighbor in $X$ and $\delta(Q)\geq d-1$.
Since $|A_i|\geq d-d_X(i)$, we have
\begin{align}\label{eqn5}
 n=s+\sum_{i\in X}|A_i|+|W|\geq s(d+1)-2e_X+|W|.
\end{align}
If $i\in B$ and no edge joins $A_i$ to any other $A_j$, then for $x\in A_i$
we have $N_Q[x]\subseteq A_i\cup W$, so $|A_i|+|W|\geq d$.

Suppose now that $r\geq3$. Then no edge joins $A_i$ to $A_j$ for distinct
$i,j\in B$, so $|A_i|+|W|\geq d$ for every $i\in B$. Choose $i\in B$
minimizing $|A_i|$. Then $|A_i|\leq\lfloor |Q|/p\rfloor$, and the other
$p-1$ nonempty sets contribute at least $p-1$ more vertices to $Q$. Hence
\begin{align}\label{eqn6}
 |Q|\geq d+p-1\quad\text{and}\quad |W|\geq d-\lfloor |Q|/p\rfloor.
\end{align}
For $r\geq4$, representatives of distinct nonempty sets $A_i$ are at
distance at least three in $Q$. Their closed neighborhoods in $Q$ are
therefore pairwise disjoint, giving $pd\leq |Q|$.

\section{Deleting vertices from a \texorpdfstring{$2$}{2}-connected graph}

In this section, we bound the size of a $2$-connected graph $H$ with a
specified edge $ab$ when deleting any vertex outside $\{a,b\}$ destroys
$2$-connectivity. We then consider deletions that retain a prescribed set.

A vertex $v$ of a $2$-connected graph $H$ is \emph{critical} if $H-v$
is not $2$-connected and \emph{noncritical} otherwise. If every vertex
is critical, we call $H$ \emph{critically $2$-connected}.
It follows from a result of Hamidoune~\cite{Ha80} that a critically $2$-connected
graph has at least two vertices of degree two.
Nebesk\'y~\cite{Ne77} showed that there are at least four such vertices when $|H|\geq6$.
Entringer~\cite{En78} characterized the critically $2$-connected graphs
of maximum size for a given order.
In our first lemma, the endvertices of $ab$ need not be critical.
We shall need an estimate involving both the order of $H$ and the number
of vertices of degree two in $V(H)\setminus\{a,b\}$.

We use the decomposition of a $2$-connected graph along its $2$-vertex cuts
described by Bondy and Murty~\cite{BM08}.
To \emph{split} $H$ at a $2$-vertex cut $\{x,y\}$, that is, a pair for which
$H-\{x,y\}$ is disconnected, form $H[V(C)\cup\{x,y\}]+xy$ for every component
$C$ of $H-\{x,y\}$. Each resulting graph is $2$-connected~\cite{BM08}.
If $xy\notin E(H)$, we call the added edge $xy$ a \emph{marker edge}.
Repeating this procedure on each of the resulting graphs, we obtain a collection
of graphs, called \emph{pieces}, each of which is either a triangle or a $3$-connected graph.

Conversely, we can recover the graph before a split by taking the union of the graphs
obtained at that split and deleting $xy$ if it was added.
This operation preserves $2$-connectivity whenever all the graphs being joined are
$2$-connected. In fact, after the deletion of any vertex other than $x$ and $y$,
at least one of the graphs is intact and contains an $(x,y)$-path avoiding $xy$.
This path can replace $xy$ in any of the other graphs.
If $x$ or $y$ is deleted, the remaining graphs are connected and have the other vertex in common.

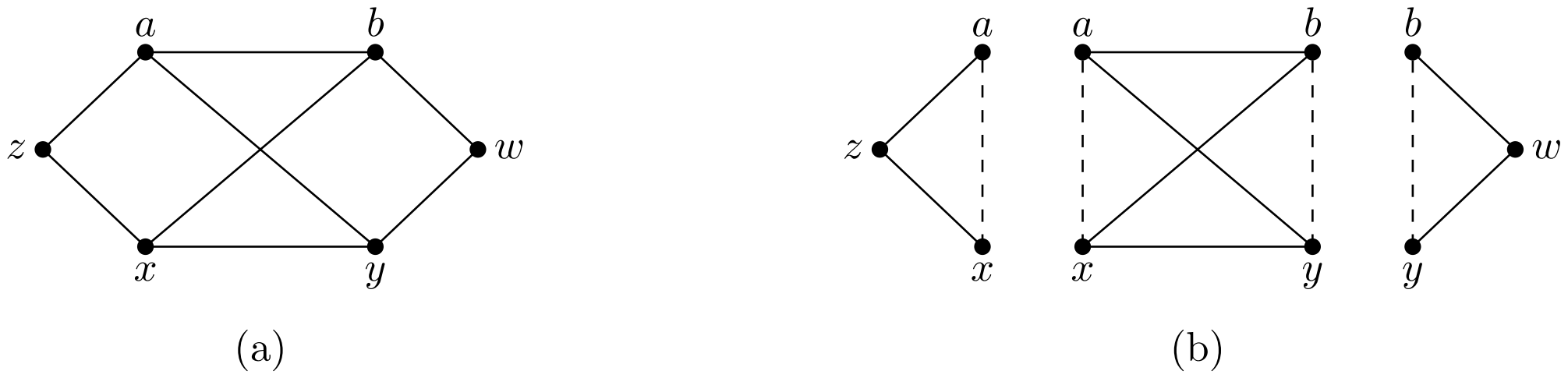
\begin{figure}[ht]
\centering
\begin{tikzpicture}[every node/.style={font=\small},line width=.5pt]
\draw (0,1.65)--(1.95,1.65)--(2.82,.825)--(1.95,0)--(0,0)--(-.87,.825)--cycle;
\draw (0,1.65)--(1.95,0) (0,0)--(1.95,1.65);
\foreach \x/\y/\lab/\pos in {0/1.65/a/above,1.95/1.65/b/above,0/0/x/below,1.95/0/y/below,-.87/.825/z/left,2.82/.825/w/right}{
\fill (\x,\y) circle(2pt) node[\pos] {$\lab$};}
\node at (.975,-.88) {(a)};
\begin{scope}[shift={(7.95,0)}]
\draw (0,1.65)--(1.95,1.65) (0,0)--(1.95,0) (0,1.65)--(1.95,0) (0,0)--(1.95,1.65);
\draw (-.85,1.65)--(-1.72,.825)--(-.85,0) (2.8,1.65)--(3.67,.825)--(2.8,0);
\foreach \x in {-.85,0,1.95,2.8}{\draw[dashed] (\x,0)--(\x,1.65);}
\foreach \x/\y/\lab/\pos in {0/1.65/a/above,1.95/1.65/b/above,0/0/x/below,1.95/0/y/below,-.85/1.65/a/above,-.85/0/x/below,2.8/1.65/b/above,2.8/0/y/below,-1.72/.825/z/left,3.67/.825/w/right}{
\fill (\x,\y) circle(2pt) node[\pos] {$\lab$};}
\node at (.975,-.88) {(b)};
\end{scope}
\end{tikzpicture}
\caption{(a) A graph $H$ with a specified edge $ab$. (b) The three pieces obtained
by splitting $H$ at $\{a,x\}$ and $\{b,y\}$, where the dashed edges are marker edges.}
\label{fig3}
\end{figure}

Fix an edge $ab$ of $H$. We arrange the pieces in a tree $T$ rooted at a
piece containing $ab$. If $H$ has no $2$-vertex cut, $T$ has just one node.
Otherwise, at the first split choose one of the resulting graphs containing
$ab$ and construct its tree recursively with $ab$ as the specified edge.
Let $\{x,y\}$ be the cut used at this split. For each of the other graphs,
construct its tree with $xy$ as the specified edge and join its root to a
node of the first tree whose piece contains $xy$. Such a node exists since
every edge of a graph occurs in at least one of its pieces.
The root of the first tree is the root of $T$.
See Figure~\ref{fig3} for an example.

\vspace{15pt}
\vspace{10pt}

Let $H_i$ be the piece at node $i$ of $T$. Pieces at adjacent nodes
intersect in exactly two vertices and the edge joining them. We shall use the following \emph{subtree property}.
For each $v\in V(H)$, the nodes $i$ with $v\in V(H_i)$ induce a subtree of $T$.
Indeed, at each split only $x$ and $y$ occur in more than one of the resulting graphs,
and both belong to the pieces at the two ends of each edge of $T$ added at that split.

For a nonroot node $i$, let $C_i$ be the vertex set shared by $H_i$
and its parent piece. For the root $i$, set $C_i=\{a,b\}$.
Put $U_i=V(H_i)\setminus C_i$ and $k_i=|U_i|$, and let $c_i$ be the number
of children of $i$. By the subtree property, each vertex outside $\{a,b\}$
belongs to a unique piece closest to the root. Thus the sets $U_i$ partition
$V(H)\setminus\{a,b\}$. We say that the vertices of $U_i$ are \emph{introduced}
at $i$. A vertex of $U_i$ can occur elsewhere only in a descendant of $i$,
and it occurs in no other piece precisely when it lies in no $C_j$ for a child $j$ of $i$.
For instance, in Figure~\ref{fig3}(b), the root corresponds to the copy of $K_4$,
and the three sets are $\{x,y\}$, $\{z\}$ and $\{w\}$.
Let $H^*=\bigcup_{i\in V(T)}H_i$. Every edge of $H$ belongs to $H^*$.
Count $ab$ first and consider each node before its children. When we reach
$i$, the edge joining the two vertices of $C_i$ has already been counted,
so $H_i$ contributes at most $\binom{k_i+2}{2}-1$ new edges. Thus
\begin{align}\label{eqn7}
\sum_{i\in V(T)}k_i=|H|-2\quad\text{and}\quad
2e(H)\leq 2e(H^*)\leq 2+\sum_{i\in V(T)}k_i(k_i+3).
\end{align}

We also use the following \emph{subdivision property}. Each $H_i$ has a
subdivision in $H$ in which its vertices represent themselves. Undo the
splits in reverse order. Whenever a marker edge used in the current
subdivision is removed, replace it by a path between its ends in another
part of that split, avoiding the marker edge. Such a path exists by
$2$-connectivity, and its internal vertices are new since the parts meet
only at the ends of the edge. In particular, $d_H(v)\geq d_{H_i}(v)$
for every $v\in V(H_i)$.

\begin{obs}\label{obs3.1}
Suppose that $v\in V(H)$ belongs to exactly one piece $H_i$.
\begin{itemize}
\item[(i)] If $H_i$ is a triangle, then $d_H(v)=2$.
\item[(ii)] If $H_i$ is $3$-connected, then $H-v$ is $2$-connected.
\end{itemize}
\end{obs}

\pf Every edge of $H$ incident with $v$ belongs to $H_i$, which gives (i)
since $\delta(H)\geq2$. For (ii), no split uses $v$ in its separating pair,
as otherwise $v$ would occur in at least two pieces. We may therefore undo
the splits with the $2$-connected graph $H_i-v$ in place of $H_i$,
showing that $H-v$ is $2$-connected. \qed

\begin{lem}\label{lem3.2}
Let $H$ be a $2$-connected graph of order $h\geq4$ with a specified edge $ab$.
Suppose that every vertex of $V(H)\setminus\{a,b\}$ is critical.
Let $L$ be the number of vertices of degree two in $V(H)\setminus\{a,b\}$
and put $k=\max_{i\in V(T)}k_i$. Then $L\geq2$, $k\leq2\lfloor L/2\rfloor$, and
\begin{align}\label{eqn8}
2e(H)&\leq4(h-2)+(h-2-L)(k-1)\notag\\
&\leq4(h-2)+(h-2-L)(L-1)\leq4(h-2)+\frac{(h-3)^2}{4}.
\end{align}
If $k=L=2$ and $2e(H)=5h-12$, then both $a$ and $b$ are noncritical in $H$.
\end{lem}

\pf If $H_i$ is $3$-connected, Observation~\ref{obs3.1}(ii) implies that
$U_i$ is covered by the sets $C_j$ over the children $j$ of $i$.
Thus $k_i\leq2c_i$ for every such node $i$. In particular, every leaf
(a node with no children) corresponds to a triangle.
Since $h\geq4$, the tree has at least two nodes.
Let $v$ be the vertex introduced at a leaf and let $x,y$ be the two vertices
shared with its parent. By Observation~\ref{obs3.1}(i), $N_H(v)=\{x,y\}$.
As $v$ is critical and $H-v$ is connected of order at least three,
$H-v$ has a cut vertex $w$. Since $H-w$ is connected, $v$ has a neighbor
in every component of $H-\{v,w\}$. Thus there are exactly two components,
one containing $x$ and the other $y$. In particular, $w\notin\{x,y\}$ and
$xy\notin E(H)$.

We claim that the parent piece $F$ is also a triangle. Otherwise $F$ is
$3$-connected, so $F-xy$ is $2$-connected. Indeed, deleting any vertex
from $F$ leaves a $2$-connected graph, which has no bridge.
In the subdivision of $F$ in $H$, any path representing an edge and
passing through $v$ must contain $xvy$. As $x,y$ are vertices of $F$,
they cannot be internal vertices of such a path. Hence only the path
representing $xy$ can use $v$. Thus $H-v$ contains a $2$-connected
subdivision of $F-xy$. Whether or not $w$ lies in this subdivision,
it contains an $(x,y)$-path avoiding $w$, contrary to the choice of $w$.

Consider a node whose subtree has at least two nodes. If it has two
or more leaves, they introduce at least two vertices counted by $L$.
Otherwise the subtree is a path ending in two triangles. The vertex $u$
introduced at the penultimate node can occur elsewhere only at the leaf.
If it does, then $u\in\{x,y\}$ and its only possible extra neighbor is $v$,
while $xy\notin E(H)$. Thus $d_H(u)=2$ in either case.

Applying this argument to $T$ gives $L\geq2$. For a $3$-connected piece
$H_i$, the subtree rooted at each child of $i$ has at least two nodes by
the claim. These subtrees introduce disjoint sets of vertices, so
$2c_i\leq L$ and $k_i\leq2\lfloor L/2\rfloor$. This last bound also holds
for triangles, where $k_i=1$.

The edge $xy$ shared by a leaf and its parent belongs to $H^*$ but not
to $H$. Hence~\eqref{eqn7} gives
$2(e(H)+1)\leq2e(H^*)\leq2+\sum_i k_i(k_i+3)$.
By the subdivision property, all $L$ vertices of degree two outside
$\{a,b\}$ are introduced at triangles, where $k_i=1$. It follows that
\begin{align}
2e(H)\leq \sum_{i\in V(T)}k_i(k_i+3)=4(h-2)+\sum_{i\in V(T)}k_i(k_i-1)\leq4(h-2)+(h-2-L)(k-1).\notag
\end{align}
The remaining inequalities in~\eqref{eqn8} follow from $k\leq L$ and
the arithmetic--geometric mean inequality applied to $h-2-L$ and $L-1$.

Finally, suppose that $k=L=2$ and $2e(H)=5h-12$. The first bound
in~\eqref{eqn8} is then attained, so $\sum_i k_i(k_i-1)=h-4$. Hence
$\sum_i k_i(2-k_i)=(h-2)-(h-4)=2$ by~\eqref{eqn7}.
Since each $k_i$ is either $1$ or $2$, exactly two pieces are triangles,
each introducing a vertex of degree two.
For any $3$-connected piece, the subtree rooted at each child must
contain both triangles. Thus each such piece has just one child.
Since $k=2$, at least one piece is $3$-connected. Both triangles lie
below it, so the root piece is $3$-connected and has order four.
It is therefore $K_4$.
By criticality and Observation~\ref{obs3.1}(ii), its two introduced vertices
form the pair shared with its child. Thus $a,b$ occur only at the root
and are noncritical by Observation~\ref{obs3.1}(ii). \qed

\begin{lem}\label{lem3.3}
Let $H$ be a $2$-connected graph and $B$ a proper subset of $V(H)$ with $|B|=p\geq2$.
If $B$ contains both endvertices of an edge of $H$ and $d_H(v)\geq2p-1$
for each $v\in V(H)\setminus B$, then $H-v$ is $2$-connected for some $v\in V(H)\setminus B$.
\end{lem}

\pf Suppose every vertex outside $B$ is critical. Construct $T$ using
an edge $ab$ with $a,b\in B$. Choose a node $i$ farthest from the root
with $R=U_i\setminus B\ne\emptyset$. Let $D$ consist of the vertices
introduced at proper descendants of $i$. Put $t=|R|$ and $q=|D|$.
By choice of $i$, $D\subseteq B\setminus\{a,b\}$, so $c_i\leq q\leq p-2$.
By the subtree property, all neighbors of vertices of $R$ lie in $C_i\cup U_i\cup D$.

If $H_i$ is a triangle, then the only vertex of $R$ has degree at most
$2+q\leq p$, a contradiction. Thus $H_i$ is $3$-connected.
By Observation~\ref{obs3.1}(ii), every vertex of $R$ belongs to $C_j$ for some
child $j$ of $i$. Hence $1\leq t\leq2c_i\leq2q$, which already excludes $p=2$.

If $z\in D$ is introduced in the subtree rooted at a child $j$ of $i$,
then $N_H(z)\cap R\subseteq C_j$ by the subtree property. Since $|C_j|=2$,
there are at most $2q$ edges between $D$ and $R$.
The sets $\{a,b\}$, $U_i\cap B$ and $D$ are disjoint subsets of $B$,
so $|U_i\cap B|\leq p-2-q$. Counting neighbors of vertices of $R$
in $C_i$, $U_i\cap B$, $R$ and $D$ gives
\begin{align}
\frac1t\sum_{v\in R}d_H(v)\leq 2+(p-2-q)+(t-1)+\frac{2q}{t}=p+q-\frac{(t-1)(2q-t)}{t}\leq p+q\leq2p-2,\notag
\end{align}
contrary to $d_H(v)\geq2p-1$ for all $v\in R$. \qed

\section{Subgraphs of small orders}

In this section, we prove the lower bound in Theorem~\ref{theo1.2} for $d=2,3$
and determine an initial interval of orders for $d\geq4$.
Throughout this section and the next, let $G$ be a $2$-connected graph of order
$n$ and minimum degree $d$ with $n<N_d$. Use $m,\rho$ as in~\eqref{eqn2} and
the notation for a shortest $X$-ear from Section 2.
Put $M=N_d-1$, so $3M\leq d^2+6d-4$ by~\eqref{eqn2}.

For $d=2$ we have $n\leq4$, so there is nothing to prove.
For $d=3$ we have $4\leq n\leq7$. Counting paths of length two gives
$\sum_{v\in V(G)}\binom{d_G(v)}2\geq3n\geq\binom n2$.
For $n<7$ the second inequality is strict, and for $n=7$ some vertex
has degree at least four by the parity of the degree sum. Thus two
paths have the same pair of ends and form a $4$-cycle.
Let $X$ be its vertex set. If some vertex outside $X$ has two neighbors
in $X$, we obtain order $5$ by adding it. Otherwise, if $n>4$, then
$\delta(G-X)\geq2$. Thus $n=7$ and $G-X$ is
a triangle, each of whose vertices has exactly one neighbor in $X$.
Two of these neighbors are distinct by $2$-connectivity. Since
$2e_X\geq4\cdot3-3=9$, $G[X]$ has at least five edges, so these two
neighbors have a common neighbor in $X$. Together with the corresponding
two vertices of the triangle, they give a $5$-cycle.
For $n=7$, apply Lemma~\ref{lem3.3} with $H=G$ and $B$ the set of ends
of any edge. Since $2|B|-1=3$, this gives order $6$. Order $n$ is
realized by $G$ itself.

Henceforth assume that $d\geq4$. Put
\begin{align}\label{eqn9}
s_0=\max\{6,d+1-\lfloor(M-1)/d\rfloor\},
\end{align}
except that we take $s_0=7$ when $d=10$.
Table~\ref{tab1} lists the small values of $M$ and $s_0$.
The extra order for $d=10$ will be used in Lemma~\ref{lem5.1}.
We record that $3s_0\geq2d-2$, since
\begin{align}
3s_0\geq3d+3-3(M-1)/d\geq2d-3+7/d>2d-3.\notag
\end{align}

\begin{table}[ht]
\centering
\caption{The values of $M$ and $s_0$ for $4\leq d\leq15$.}
\label{tab1}
\medskip
\renewcommand{\arraystretch}{1.16}
\begin{tabular}{@{}lrrrrrrrrrrrr@{}}
\hline
$d$   &4&5&6&7&8&9&10&11&12&13&14&15\\
$M$   &12&16&20&29&34&39&52&58&64&81&88&95\\
$s_0$ &6&6&6&6&6&6&7&7&8&8&9&10\\
\hline
\end{tabular}
\end{table}

\begin{lem}\label{lem4.1}
For every integer $\ell$ with $4\leq\ell\leq\min\{s_0,n\}$, $G$ contains
a $2$-connected subgraph of order $\ell$.
\end{lem}

\pf For $d=12$ and $d=14$ we have $d(d-1)>2(M-1)$ by Table~\ref{tab1}.
For $d\geq15$, this follows from $3d(d-1)-6(M-1)\geq(d-1)(d-14)$.
In all these cases $d+1-\lfloor(M-1)/d\rfloor\geq6$, so $n\leq M$
and Lemma~\ref{lem2.1} give the required orders.
We may therefore assume that $4\leq d\leq11$ or $d=13$.
Then $d(d-1)>M-1$ by Table~\ref{tab1}, so the same count of paths of
length two as for $d=3$ gives a $4$-cycle.

We next show that $G$ contains a $5$-cycle or a $K_{2,3}$, either of which
gives $5\in S_2(G)$. Suppose that $G$ contains neither.
Thus any two distinct vertices have at most two common neighbors.
If $G$ contains no triangle, fix $u\in V(G)$. Counting paths of length two
from $u$ gives at least $d(d-1)/2$ vertices at distance two, since
there are at least $d(d-1)$ such paths and at most two end at each vertex.
These vertices at distance two are pairwise nonadjacent. An edge between
two of them would give a triangle if they share a neighbor in $N(u)$
and a $5$-cycle otherwise. Fix $x\in N(u)$. Each of the at least $d-1$ vertices
in $N(x)\setminus\{u\}$ has at most two neighbors in $N(u)$ and hence
at least $d-2$ neighbors at distance three from $u$. Each of the latter
is counted at most twice, by the common neighbor bound with $x$. Thus
\begin{align}
n\geq1+d+\frac{d(d-1)}2+\frac{(d-1)(d-2)}2=d^2-d+2>M.\notag
\end{align}

Otherwise, let $C$ be a triangle. At most one vertex outside $C$ has two
or more neighbors in $C$. Indeed, if two such vertices are adjacent to
the same pair in $C$, that pair has three common neighbors. Otherwise
their pairs can be written as $\{i,j\}$ and $\{j,k\}$, giving a $5$-cycle
with the edge $ik$.
For $i\in V(C)$ let $D_i$ consist of the vertices whose only neighbor in
$C$ is $i$, and put $D_i'=\bigcup_{x\in D_i}(N_G[x]\setminus\{i\})$.
Then $|D_i|\geq d-3\geq1$, so $|D_i'|\geq d$.
The three sets $D_i'$ are disjoint, since an edge or a common neighbor
between vertices of different $D_i$ would give a $5$-cycle using two
edges or one edge of $C$, respectively.
For each $y\in D_i'$, every neighbor of $y$ in $D_i$ is a common
neighbor of $y$ and $i$. Hence $|N(y)\cap D_i|\leq2$.
Counting the ordered pairs $(x,y)$ with
$x\in D_i$ and $y\in N(x)\setminus\{i\}$ gives $2|D_i'|\geq(d-3)(d-1)$.
Thus $n\geq3+3\max\{d,(d-3)(d-1)/2\}>M$ by Table~\ref{tab1}, a contradiction.

Suppose that an order in $\{6,\ldots,\min\{s_0,n\}\}$ is missing, and
let $\ell$ be the least such order. In particular, $\ell-2\in S_2(G)$.
We distinguish two cases according to $d$.

\medskip

\noindent\textbf{Case 1.} $4\leq d\leq9$.

\medskip

By Table~\ref{tab1}, $s_0=6$, so $\ell=6$.
Let $X$ be the vertex set of a $5$-cycle or a $K_{2,3}$ as above.
Take a shortest $X$-ear $P=av_1\cdots v_rb$.
Then $r\geq2$ by~\eqref{eqn4}.
Since $M\leq5d-6$, inequality~\eqref{eqn5} gives $2e_X\geq5(d+1)-M\geq11$.

We use the following consequence of Lemma~\ref{lem3.2}.
If $F$ is a $2$-connected graph of order five with $e(F)\geq7$, then
for any edge of $F$ there is a noncritical vertex distinct from its ends.
Otherwise~\eqref{eqn8} with $h=5$ would give $2e(F)\leq13$.

Suppose $e_X=6$. Then $G[X]$ contains a $4$-cycle $C$, since it is
either a $K_{2,3}$ or a $5$-cycle with one extra edge. Let $z$ be the
remaining vertex. As $d_X(z)\geq2$, both edges of $G[X]$ not on $C$
are incident with $z$. Choose $i\in V(C)$ nonadjacent to $z$. Then $d_X(i)=2<d$,
so $i\in B$. An edge from $A_i$ to some $A_j$ with $j\ne i$ would give
an $X$-ear with ends $i,j$ and two internal vertices. If $j\ne z$, adding
this ear to $C$ gives order six. If $j=z$, then $G[X]+iz$ has seven
edges. Applying the preceding observation to the edge $iz$ gives a
noncritical vertex $w\notin\{i,z\}$ of $G[X]+iz$. Thus $Z=\{w\}$
satisfies~\eqref{eqn4} for this ear, again giving order six.
Thus no such edge exists, and $|A_i|+|W|\geq d$ by Section 2. Hence
\begin{align}
 n\geq5+d+\sum_{j\in X\setminus\{i\}}(d-d_X(j))=5d-5>M.\notag
\end{align}

We may therefore assume $e_X\geq7$. Applying the same observation to
$G[X]+ab$ excludes $r=2$ by~\eqref{eqn4}. If $r\geq4$, then $pd\leq n-5$
by Section 2. For $d=4$, this gives $8\leq n-5\leq7$. For $d\geq5$,
every $i\in X$ has $d_X(i)\leq4<d$, so $p=5$ and $5d\leq M-5$, also
impossible.
Thus $r=3$. If $a,b$ have a common neighbor in $X$, then $P$ and the
corresponding two-edge path form a $6$-cycle. Hence $e_X\leq1+3+3=7$.
Equality forces the three vertices of $X\setminus\{a,b\}$ to induce
a triangle and each to have exactly one neighbor in $\{a,b\}$.
Denote these vertices by $i,j,k$. Since $d_X(i)=d_X(j)=3<d$, take
$x\in A_i$ and $y\in A_j$. Since $r=3$, Section 2 gives
$N_Q[x]\subseteq A_i\cup W$ and $N_Q[y]\subseteq A_j\cup W$.
Since $x$ and $y$ are nonadjacent, an intersection of these closed
neighborhoods would give a common neighbor $w$ and hence the $6$-cycle
$ixwyjki$. Thus $|A_i|+|A_j|+|W|\geq2d$. As $2e_X=14$, we obtain
\begin{align}
 n\geq5+2d+\sum_{v\in X\setminus\{i,j\}}(d-d_X(v))=5d-3>M.\notag
\end{align}

\medskip

\noindent\textbf{Case 2.} $d\in\{10,11,13\}$.

\medskip

By Table~\ref{tab1}, $\ell\in\{6,7,8\}$, and $\ell=8$ is possible only for $d=13$.
Put $\eta=2(n-1)-d(d-1)$. For an arbitrary $u\in V(G)$, use $c_u(x)$
and $R_u(v)$ as in Lemma~\ref{lem2.1}. Counting paths of length two from $u$ gives
\begin{align}
\sum_{x\ne u}c_u(x)=\sum_{v\in N(u)}(d_G(v)-1)\geq d(d-1),
\quad\text{so}\quad \sum_{x\ne u}(2-c_u(x))\leq\eta.\notag
\end{align}
We first show that $G$ contains no $K_{2,3}$.
Let $T_u=\{x\in V(G)\setminus\{u\}:c_u(x)\geq3\}$ and let $I$ be the
set of vertices in $N(u)$ with a neighbor in $T_u$. For each $v\in I$,
we have $R_u(v)\cap T_u\ne\emptyset$, so $|R_u(v)|\leq\ell-3$ by~\eqref{eqn3}.
Thus at least $d-1-|R_u(v)|\geq d+2-\ell$ vertices $x\in N(v)\setminus\{u\}$
satisfy $c_u(x)=1$. These sets are disjoint for distinct $v$, since $v$
is the unique common neighbor of $u$ and $x$.

For every $x\ne u$, we have $c_u(x)\leq\ell-3$, since otherwise a
$K_{2,\ell-2}$ gives order $\ell$. For $x\in T_u$, each common
neighbor $v$ of $u$ and $x$ belongs to $I$ and satisfies $x\in R_u(v)$.
Consequently,
\begin{align}
\sum_{x\in T_u}(c_u(x)-2)
\leq\frac{\ell-5}{\ell-3}\sum_{x\in T_u}c_u(x)
\leq\frac{\ell-5}{\ell-3}\sum_{v\in I}|R_u(v)|
\leq(\ell-5)|I|.\notag
\end{align}
Combining these estimates gives
\begin{align}
\eta\geq(d+2-\ell)|I|-(\ell-5)|I|=(d+7-2\ell)|I|.\notag
\end{align}
For $d=10,11,13$, Table~\ref{tab1} gives $\eta\leq12,4,4$, respectively.
If $I\ne\emptyset$, then $|I|\geq3$, so the only possibility is
$(d,\ell)=(10,7)$ with $|I|\in\{3,4\}$.

If $|I|=3$, every $x\in T_u$ is adjacent to all three vertices of $I$
and has $c_u(x)=3$. Thus $|T_u|\leq2$, since three vertices of $T_u$
together with $u$ and $I$ would give a $K_{3,4}$ of order seven.
Hence $\eta\geq5\cdot3-2=13$, a contradiction.

Suppose that $|I|=4$. By the disjointness established above, at least
$4\cdot5=20$ vertices $x$ satisfy $c_u(x)=1$. Since
$\sum_{x\ne u}(2-c_u(x))\leq\eta\leq12$ and $c_u(x)\leq4$ for $x\ne u$,
we obtain
\begin{align}
8=20-12\leq\sum_{x\in T_u}(c_u(x)-2)
\leq\frac12\sum_{x\in T_u}c_u(x)
\leq\frac12\sum_{v\in I}|R_u(v)|\leq8.\notag
\end{align}
As $c_u(x)-2<c_u(x)/2$ when $c_u(x)=3$, equality forces $c_u(x)=4$
for all $x\in T_u$, and hence $|T_u|=4$. Each vertex of $T_u$ is therefore
adjacent to all four vertices of $I$. Since $G$ is simple, $T_u\cap I=\emptyset$.
Thus $G$ contains a $K_{4,4}$ and hence a $K_{3,4}$, a contradiction.
It follows that $I=\emptyset$. Since $u$ was arbitrary, $G$ contains no $K_{2,3}$.

Choose $Y\subseteq V(G)$ with $|Y|=\ell-2$ and $G[Y]$ $2$-connected,
which is possible by the minimality of $\ell$. Choose $u\in Y$ of maximum
degree $\lambda=d_Y(u)$ in $G[Y]$. As $c_u(x)\leq2$ for all $x\ne u$,
at most $\eta$ vertices $x$ have $c_u(x)=1$.
Fix $v\in N(u)\cap Y$. Each $x\in R_u(v)$ determines a unique common
neighbor $y\ne v$ of $u$ and $x$. Distinct $x$ give distinct $y$, since
otherwise $v$ and $y$ would have three common neighbors including $u$.
At least one of $x,y$ belongs to $Y$, since otherwise the $4$-cycle
$uvxyu$ and $G[Y]$ share the edge $uv$ and their union is $2$-connected
of order $\ell$. At most $d_Y(v)-1$ of the distinct $x$ and at most
$\lambda-1$ of the distinct $y$ lie in $Y$. Hence
$|R_u(v)|\leq d_Y(v)+\lambda-2$.

For each $v\in N(u)\cap Y$, at least $d-1-|R_u(v)|$ vertices
$x\in N(v)\setminus\{u\}$ satisfy $c_u(x)=1$. These sets are disjoint
for distinct $v$. Consequently,
\begin{align}
12\geq\eta
&\geq\sum_{v\in N(u)\cap Y}\bigl(d-1-|R_u(v)|\bigr)\notag\\
&\geq\lambda(d+1-2\lambda)+\sum_{v\in N(u)\cap Y}\bigl(\lambda-d_Y(v)\bigr).\notag
\end{align}
Every summand in the last sum is nonnegative by the choice of $u$.
Since $2\leq\lambda\leq\ell-3\leq5$, the first term on the right is at
least $14$ if $\lambda\in\{2,3\}$. If $\lambda=5$, then $\ell=8$ and
$d=13$, so this term is $20$. Thus $\lambda=4$, whence $4(d-7)\leq12$
and $d=10$. Now $7=\lambda+3\leq\ell\leq s_0=7$ by Table~\ref{tab1}.
The first term is therefore $12$,
so the last sum vanishes. Hence all four neighbors of $u$ in $Y$ have
degree four in $G[Y]$. Since $|Y|=5$, we have $G[Y]=K_5$, contrary to
the absence of a $K_{2,3}$. \qed

\section{Proof of Theorem~\ref{theo1.2}}

In this section, we prove Theorem~\ref{theo1.2}. Let $d\geq4$ and let $G[X]$ be $2$-connected with $s_0\leq s=|X|<n$.
For a shortest $X$-ear $P=av_1\cdots v_rb$, we may assume $r\geq2$,
since $Z=\emptyset$ satisfies~\eqref{eqn4} if $r=1$.

\begin{lem}\label{lem5.1}
If $r\in\{2,3\}$, then $G$ has a $2$-connected subgraph of order $s+1$.
\end{lem}

\pf Suppose that $s+1\notin S_2(G)$. Choose a largest set
$Z\subseteq X\setminus\{a,b\}$ with $|Z|\leq r-1$ such that
$H=G[X\setminus Z]+ab$ is $2$-connected. The empty set is admissible,
and~\eqref{eqn4} excludes $|Z|=r-1$. Put $j=|Z|$ and $h=|H|=s-j$.
Then $j\leq r-2\leq1$ and $h\geq5$. Every vertex of $V(H)\setminus\{a,b\}$
is critical in $H$, since otherwise we could add it to $Z$.

Let $L$ and $k$ be as in Lemma~\ref{lem3.2}. Each of the $L$ vertices
of degree two outside $\{a,b\}$ has degree at most $2+j<d$ in $G[X]$.
All of them therefore belong to $B$, so $p\geq L+2\geq4$.
For real $x$, put
\begin{align}\label{eqn10}
 g(x)=4(x-2)+\frac{(x-3)^2}{4}.
\end{align}
If $j=0$, then $e_X\leq e(H)$ and~\eqref{eqn5} gives
\begin{align}\label{eqn11}
 n\geq h(d+1)-2e(H).
\end{align}

Suppose first that $d=4$. If $r=3$, then~\eqref{eqn6} gives
$|Q|\geq d+p-1\geq7$, whereas $|Q|\leq12-6=6$.
Thus $r=2$, $j=0$ and $h=s\geq6$.
Each of the $L$ vertices has at least two neighbors in $Q$, so
$2L\leq|Q|\leq6$ by the disjointness of the sets $A_i$.
Hence $k\leq2\lfloor L/2\rfloor\leq2$. By~\eqref{eqn8},
$2e(H)\leq5h-12$, with equality only if $k=L=2$.
Now~\eqref{eqn11} gives $12\geq n\geq5h-2e(H)\geq12$.
Equality forces $H=G[X]$, $W=\emptyset$ and $|A_i|=4-d_X(i)$ for all
$i\in X$ by~\eqref{eqn5}. Also $a,b$ are noncritical by Lemma~\ref{lem3.2}.

Choose $i\in X\setminus\{a,b\}$ of degree two in $H$.
Since $|A_i|+|W|=2<d$, Section 2 gives an edge $ww'$ with $w\in A_i$ and
$w'\in A_{i'}$ for some $i'\ne i$. Choose $v\in\{a,b\}\setminus\{i,i'\}$.
Then $H-v$ is $2$-connected, and adding the ear $iww'i'$ gives order $s+1$,
a contradiction.

Henceforth $d\geq5$. We first show that $k\leq d-3$.
Each of the $L$ vertices has at least $d-2-j$ neighbors in $Q$.
If $j=1$, then $r=3$, so for any one of these vertices $i$ we have
$|A_i|+|W|\geq d$. Counting the disjoint sets in $Q$ gives
\begin{align}\label{eqn12}
L\leq\frac{M-s}{d-2}\quad\text{if }j=0,\qquad
L\leq1+\frac{M-s-d}{d-3}\quad\text{if }j=1.
\end{align}
For $d=5,6,7$, using $s\geq6$ in~\eqref{eqn12} gives $L\leq3,3,5$,
respectively, so $k\leq2\lfloor L/2\rfloor\leq d-3$.
For $d\geq8$, the bound $3M\leq d^2+6d-4$ gives
$M-6<(d-2)^2$ and $M-d-6<(d-3)^2$, so $k\leq L\leq d-3$.

For any real $x\leq h$, we use $k\leq L$ and $k+3\leq d$ in~\eqref{eqn8}
and complete the square using~\eqref{eqn10} to obtain
\begin{align}
2e(H)&\leq4(h-2)+(h-2-k)(k-1)\notag\\
&=g(x)-\frac{(x-1-2k)^2}{4}+(k+3)(h-x)\leq g(x)+d(h-x).\notag
\end{align}

Suppose $j=1$, so $r=3$, and write $Z=\{z\}$. We claim that $d_X(z)\leq h-1$.
Otherwise $z$ is adjacent to every vertex of $H$. Starting with $a,b$,
add one adjacent vertex at a time to obtain a set $U\subseteq V(H)$ of
size $h-2$ with $H[U]$ connected. This is possible since $H$ is connected
and $h\geq5$. Then $G[U\cup\{z\}]+ab$ is $2$-connected, since deleting
$z$ leaves $H[U]$ and any other deletion leaves $z$ adjacent to all
remaining vertices. Put $Z'=V(H)\setminus U$. Since $a,b\in U$, we have
$Z'\subseteq X\setminus\{a,b\}$, $|Z'|=2=r-1$ and $X\setminus Z'=U\cup\{z\}$.
Thus $Z'$ satisfies~\eqref{eqn4}, a contradiction.

Since $\sum_{i\in X\setminus\{z\}}d_X(i)=2e_X-d_X(z)\leq2e(H)+d_X(z)$,
summing $|A_i|\geq d-d_X(i)$ over $i\in X\setminus\{z\}$ gives
\begin{align}\label{eqn13}
n\geq h+1+hd-2e(H)-d_X(z)+|A_z|+|W|\geq hd+2-2e(H)+|A_z|+|W|.
\end{align}
If $A_z=\emptyset$, then $h\geq d_X(z)+1\geq d+1$. Applying the bound
on $2e(H)$ with $x=d+1$, we obtain
\begin{align}
 n\geq d(d+1)+2-g(d+1)+|W|.\notag
\end{align}
For $d\geq8$, we have
$12(d(d+1)+2-g(d+1)-M)\geq5d^2-48d+76>0$.
For $d=5,6,7$, the upper bounds $M-d-2$ on $|Q|$ are $9,12,20$,
respectively. By~\eqref{eqn6} and $p\geq4$, the corresponding lower
bounds on $|W|$ are $3,3,2$. Substitution gives lower bounds of
$3/4$, $3$ and $3/4$ on $n-M$, respectively, again a contradiction.
Hence $A_z\ne\emptyset$ and $|A_z|+|W|\geq d$.

For both values of $j$, take any real $x\leq s_0$. Since $x-j\leq h$,
the preceding bound gives $2e(H)\leq g(x-j)+d(s-x)$.
Substituting in~\eqref{eqn11} for $j=0$ and in~\eqref{eqn13} for $j=1$,
and using $s\geq x$, we obtain
\begin{align}\label{eqn14}
n\geq\phi_j(x),\qquad
\phi_j(x)=
\begin{cases}
x(d+1)-g(x),&\text{if }j=0,\\
xd+2-g(x-1),&\text{if }j=1.
\end{cases}
\end{align}
For $5\leq d\leq13$, Table~\ref{tab1} gives $s_0\leq8$ and
$4(\phi_0(s_0)-M)=7,15,3,7,11,4,8,39,3$, respectively.
Since $4(\phi_1(s_0)-\phi_0(s_0))=17-2s_0>0$, both bounds in~\eqref{eqn14} exceed $M$.
For $d=10$, the choice $s_0=7$ is needed here, as $4(\phi_0(6)-M)=-17$.
For $d\geq14$, take $x=(2d-2)/3\leq s_0$ as observed after~\eqref{eqn9}.
Using $3M\leq d^2+6d-4$ again, we obtain
\begin{align}
36(\phi_0(x)-M)&\geq8d^2-124d+287>0,\notag\\
36(\phi_1(x)-M)&\geq8d^2-136d+452>0.\notag
\end{align}
In either case $n>M$, a contradiction. \qed

\bigskip

We next bound $r$ in terms of $d$ and $p$ when $r\geq4$.

\begin{lem}\label{lem5.2}
If $r\geq4$, then $s\geq d+1$ and $r\leq d-2p+3$.
\end{lem}

\pf Recall that $pd\leq |Q|$ by Section 2. Also $s\geq s_0>m$,
since $3s_0\geq 2d-2$ and $3m\leq d+2$ for $d\geq5$, while
$s_0=6$ for $d=4$. If $p=s$, then $n\geq s(d+1)\geq N_d$,
a contradiction. Thus some vertex of $X$ has all its neighbors in $X$,
so $s\geq d+1$. Consequently,
\begin{align}\label{eqn15}
 |Q|<N_d-(d+1)=m(d+1)-\rho=(d-2)m+d.
\end{align}

For each $x\in B\setminus\{a,b\}$ choose $u_x\in A_x$.
By Section 2, the vertices $u_x$, together with $v_1$ and $v_r$, are
pairwise at distance at least $r-1$ in $Q$. Thus $v_1\cdots v_r$ is a
shortest $(v_1,v_r)$-path in $Q$. For $x\in B\setminus\{a,b\}$ and
$1\leq i\leq r$, applying the triangle inequality at the two ends gives
\begin{align}\label{eqn16}
\operatorname{dist}_Q(u_x,v_i)\geq\max\{r-i,i-1\}.
\end{align}
For $1<i<r$, the vertex $v_i$ has no neighbor in $X$. Otherwise the
edge to such a neighbor and the segment of $P$ to an end distinct from
that neighbor give a shorter $X$-ear. Hence $|N_Q[v_i]|\geq d+1$
for $1<i<r$, while every closed neighborhood in $Q$ has size at least $d$.

Put $q=p-2$, $t=\lceil r/3\rceil$ and $c=3t-r\in\{0,1,2\}$.
If $c\leq1$, choose $v_2,v_5,\ldots,v_{3t-1}$. If $c=2$, choose
$v_1,v_4,\ldots,v_{3t-2}$. The first list ends at $v_{r-1}$ if $c=0$
and at $v_r$ if $c=1$, while the second list includes both ends.
Thus exactly $c$ of the $t$ chosen vertices belong to $\{v_1,v_r\}$.
Since every subpath of $v_1\cdots v_r$ is a shortest path in $Q$,
the chosen vertices are pairwise at distance at least three.
Each chosen index $i$ satisfies $\max\{r-i,i-1\}\geq3$, since $i=1$,
$i\geq4$, or $i=2$ and $r\geq5$. By~\eqref{eqn16}, the closed
neighborhoods of all $t+q$ chosen vertices, including the $u_x$, are
therefore pairwise disjoint. It follows that
\begin{align}
 |Q|\geq t(d+1)-c+qd=(d-2)(t+q)+r+2q.\notag
\end{align}
If $r+2q\geq d$, then $3(t+q)\geq r+2q\geq d$, so $t+q\geq m$.
Then $|Q|\geq(d-2)m+d$, contrary to~\eqref{eqn15}. Hence
$r\leq d-1-2q=d-2p+3$. \qed

\bigskip

We are now ready to prove Theorem~\ref{theo1.2}.

\bigskip

\noindent\textbf{Proof of Theorem~\ref{theo1.2}.}
Let $G$ be a $2$-connected graph of order $n<N_d$ with $\delta(G)=d$.
Suppose that some order in $\{4,\ldots,n\}$ is missing, and let $s+1$ be
the least such order.
By Section 4 and Lemma~\ref{lem4.1}, $d\geq4$ and $s\geq s_0$. Choose a set $X$ of $s$ vertices
inducing a $2$-connected subgraph, which is possible since $s\in S_2(G)$
and adding edges preserves $2$-connectivity. For a shortest $X$-ear $P$,
we have $r\geq4$ by~\eqref{eqn4} and Lemma~\ref{lem5.1}.
Hence $s\geq d+1$ and $r\leq d-2p+3$ by Lemma~\ref{lem5.2}.

Keep $B$ fixed. Starting with $G[X]+ab$, we delete $r-1$ vertices
outside $B$ one at a time, preserving $2$-connectivity.
Suppose we have deleted a set
$Z\subseteq X\setminus B$ of $j$ vertices, where $0\leq j\leq r-2$, and
$H=G[X\setminus Z]+ab$ is $2$-connected. Then $|H|=s-j\geq d-r+3\geq2p>p$.
For each $v\in V(H)\setminus B$ we have $N_G(v)\subseteq X$, so
\begin{align}
d_H(v)\geq d-j\geq d-r+2\geq2p-1.\notag
\end{align}
As $a,b\in B$ and $ab\in E(H)$, Lemma~\ref{lem3.3} gives a further vertex
outside $B$ whose deletion preserves $2$-connectivity.
After $r-1$ deletions, replacing $ab$ by $P$ as in~\eqref{eqn4} gives a
$2$-connected subgraph of order $s-(r-1)+r=s+1$, a contradiction.
Thus $\{4,\ldots,n\}\subseteq S_2(G)$ whenever $n<N_d$.
The graph $J_d$ in Section 1 has order $N_d$, minimum degree $d$ and
no $2$-connected subgraph of order $d+2$. Hence the least possible order
is $N_d$. \qed

\section{Concluding remarks}

In this section, we return to the problem of Yin and Wu~\cite{YW26}
and determine $f(n,2,4)$ for infinitely many values of $n$.

\begin{coro}\label{coro6.1}
For each integer $n\geq5$, let $t=\lceil(\sqrt{3n+1}+1)/3\rceil$. Then
\begin{align}
\left\lfloor\frac nt\right\rfloor\leq f(n,2,4)\leq\lfloor\sqrt{3n+1}\rfloor-1.\notag
\end{align}
In particular, $f(n,2,4)=\sqrt{3n}+O(1)$.
Moreover, $f(N_d,2,4)=d+1$ for each integer $d\geq2$.
For each integer $d\geq2$ with $3\nmid d$, we have $f(n,2,4)=d+1$ whenever
$N_d\leq n<N_{d+1}$.
\end{coro}

\pf Let $w=\sqrt{3n+1}$. The least integer strictly greater than $w-2$
is $\lfloor w\rfloor-1$, so Theorem~\ref{theo1.3} gives the upper bound.

For $n=5$, the $5$-cycle has minimum degree two and misses order four,
so $f(5,2,4)\geq3$. The upper bound gives equality. Suppose $n\geq6$.
By the choice of $t$, we have $(t-1)(3t-5)<n\leq t(3t-2)$.
Also $n\geq3t$, since this is clear for $t=2$ and
$(t-1)(3t-5)+1\geq3t$ for $t\geq3$. Choose integers $n_1,\ldots,n_t$
in $\{\lfloor n/t\rfloor,\lceil n/t\rceil\}$ with sum $n$. Then
$3\leq n_i\leq3t-2$. The construction in Section 1 with
these orders and no identifications gives a $2$-connected graph of
minimum degree $\lfloor n/t\rfloor-1$ missing order $3t-1$.
This proves the lower bound. The asymptotic formula follows since
$t<(w+4)/3$ and hence $n/t>3n/(w+4)=w-4+15/(w+4)$.

By~\eqref{eqn2}, $N_d=2d+1+(d-2)\lceil d/3\rceil$ increases strictly
for $d\geq2$. Suppose $N_d\leq n<N_{d+1}$. Every $2$-connected graph $G$
of order $n$ with $\delta(G)\geq d+1$ satisfies $n<N_{d+1}\leq N_{\delta(G)}$.
Thus Theorem~\ref{theo1.2} gives $f(n,2,4)\leq d+1$.
At $n=N_d$, the graph $J_d$ shows that equality holds.
In particular, taking $d=3u-3$ gives $f(u(3u-2),2,4)=3u-2$ for every
integer $u\geq2$.

Suppose now that $3\nmid d$. With $m,\rho$ as in~\eqref{eqn2}, we have
$\rho\in\{1,2\}$. Put $k=m+1$, so $N_d=k(d+1)-\rho$ and
$N_{d+1}=k(d+2)-(\rho-1)$. If $N_d\leq n\leq k(d+1)$, make
$c=k(d+1)-n$ identifications in place of the $\rho$ used in $J_d$,
so $0\leq c\leq\rho$. Since $3k-c\geq d+3$, order $d+2$ is missing.
If $k(d+1)<n<N_{d+1}$, use the construction of Section 1 with $k$ copies
and no identifications. Take $n-k(d+1)$ copies of order $d+2$ and the
remaining copies of order $d+1$. At least one
copy has order $d+1$, since $n<k(d+2)$. As $d+2\leq3k-2$, order $3k-1$
is missing. Both graphs are $2$-connected with minimum degree $d$,
giving the required lower bound. \qed

\bigskip
\bigskip

{\bf Acknowledgements.}
This work was supported by the National Natural Science Foundation of China (No. 12171239).

\section*{Declaration of generative AI use}
\noindent During the preparation of this work, the authors used ChatGPT to discuss proof strategies,
check proofs, and improve the language and readability of the manuscript.
The authors take full responsibility for the accuracy and integrity of the work.

\end{document}